\documentclass[11pt,reqno]{amsart}
\usepackage[T1]{fontenc}
\usepackage[utf8]{inputenc}
\usepackage{lmodern}
\usepackage{amsmath,amssymb,amsthm,mathtools}
\usepackage[margin=1in]{geometry}
\usepackage[pdftex,pagebackref=true,backref=true,bookmarksopen=true]{hyperref}
\usepackage[en-US]{datetime2} \DTMsettimestyle{iso} \date{\today}

\theoremstyle{plain}
\newtheorem{thm}{Theorem}
\newtheorem{lm}[thm]{Lemma}

\newtheorem{remark}[thm]{Remark}

\newcommand{\R}{{\mathbb R}}

\begin{document}
\title{$L^1$-Analyticity of Divergence-Form Diffusion Semigroups: Four Examples}
\author{M.A.~Perelmuter}
\address{SCAD Soft Ltd., 3a Osvity Street, Kyiv, 03037, Ukraine}
\email{mikeperelmuter@gmail.com}

\maketitle
\begin{abstract}
We study $L^1$-analyticity of symmetric divergence-form diffusion semigroups with unbounded coefficients. Four examples illustrate both analyticity and its failure. We construct two non-analytic semigroups, one with a diffusion coefficient singular at a single interior point and another with smooth, uniformly positive definite coefficients growing at infinity. We also present two analytic semigroups, one associated with a radial singularity at the origin and the other with a radial coefficient growing polynomially at infinity. In particular, the examples show that radial and anisotropic diffusion coefficients with singularities of the same order may lead to different $L^1$-analyticity properties.
\end{abstract}

\section{Introduction}
\label{sec:intro}

Let $\Omega\subset\mathbb R^d$ be open and let $A=(a_{ij})$ be a measurable, real symmetric, positive definite coefficient matrix on $\Omega$ for which the associated form is closable. The nonnegative divergence-form operator $Lu=-\operatorname{div}(A\nabla u)$ determines, via its associated Dirichlet form on $L^2(\Omega)$, a consistent family of submarkovian contraction $C_0$-semigroups $T_p(t)$ on $L^p(\Omega)$, $1\le p<\infty$ (see \cite[Chapter~1]{Davies1989}). By Stein's interpolation theorem, the semigroup $T_p$ is bounded and holomorphic in the sector
$$\left\{z\in\mathbb C:\ |\arg z|<\frac{\pi}{2}\left(1-\left|\frac{2}{p}-1\right|\right)\right\}, \qquad 1<p<\infty.$$
(See \cite[Chapter~3, Theorem~1]{Stein}.)\footnote{This sector can be enlarged to $ \left\{z\in\mathbb{C}:|\operatorname{arg} z|<\frac{\pi}{2}-\operatorname{arctan}\frac{|p-2|}{2\sqrt{p-1}}\right\}$ (see \cite{Okazawa,LiskevichPerelmuter1995}).}

 For bounded uniformly elliptic coefficients, Gaussian heat-kernel estimates~\cite{Aronson1968} yield $L^1$-analyticity (indeed, bounded analyticity), including the optimal angle $\pi/2$.
More precisely, the availability of Gaussian bounds for the heat kernel allows one to conclude analyticity of the semigroup for the whole range $1\le p<\infty$, with angle of analyticity $\frac{\pi}{2}$ (see \cite{Ouhabaz1995}, \cite{Arendt1997}, \cite{Davies1995}), provided analyticity is already known on some single space $L^{q}$ (typically $q=2$, where it follows automatically from self-adjointness).
\footnote{ $L^1$-analyticity persists even when the Gaussian bounds are replaced by pseudo-Gaussian bounds (see \cite{Hieb}).}\footnote{Stewart \cite{Stewart1}, \cite{Stewart2} proved holomorphy of the semigroup generated by elliptic operators on the space $C(\overline{\Omega})$ or
$C_{0}(\Omega)=\{f\in C(\overline{\Omega}):f_{|\partial\Omega}=0\}$ for bounded regular $\Omega$ and for various boundary conditions. Using Stewart’s result, Amann \cite{Amann} proved holomorphy on $L^{1}(\Omega)$ by duality arguments. }

Thus, for bounded uniformly elliptic coefficients, the picture on $L^1(\Omega)$ is satisfactory, and for unbounded coefficients the interior of the scale, $1<p<\infty$, remains entirely unaffected. Unbounded coefficients may lead to a loss of analyticity in $L^1(\Omega)$. This is the question studied in this paper.

Loss of $L^1$-analyticity can have (at least) two entirely different origins. It can be caused by the geometry of the domain $\Omega$ and boundary conditions (see the concluding remarks at the end of this paper).
Alternatively, it can be caused by unboundedness of the diffusion coefficient $A$ itself.

Most existing results on elliptic operators with unbounded diffusion coefficients concern operators in non-divergence form, such as $Lu=m(x)\Delta u$ or $Lu=\operatorname{tr}(A(x)D^2u)$ (see, e.g., \cite{CanVes,MeSpi1}). The coefficients may be unbounded locally or at infinity.
Results for divergence-form operators $-\operatorname{div}(A(x)\nabla u)$ with unbounded diffusion matrices are less common. Most studies of divergence-form operators with growing coefficients assume that the diffusion matrix is bounded and allow unbounded drift or potential terms (see \cite{Drift1,Drift2,PRS}).
An exception is \cite{ALM2023}, which establishes $L^1$-analyticity for divergence-form operators with unbounded diffusion coefficients. This result requires a compatibility condition between the diffusion coefficients and the potential.

The present paper addresses the divergence-form case directly and shows that both outcomes --- loss and preservation of $L^1$-analyticity --- occur.

The two non-analyticity results are based on the approximate-eigenfunction method of Voigt~\cite{Voigt96}. To disprove analyticity, it suffices to construct quasimodes (approximate eigenfunctions) with spectral parameters that contradict the sectorial resolvent estimate. We first give this
construction for a single interior singularity in Section~\ref{sec:local}, and contrast it with a radial singularity for which the associated semigroup is analytic in $L^1$ in Section~\ref{sec:radial}.

Voigt~\cite{Voigt96} constructed an example of a non-analytic diffusion semigroup with a degenerate diffusion matrix. In Section~\ref{sec:voigt}, we modify his example to remove the degeneracy while preserving non-analyticity. The proof uses the same approximate-eigenfunction principle. Finally, Section~\ref{sec:ForLo} applies the theorem of Fornaro and Lorenzi~\cite{ForLo} to the radial coefficient $a(x)=(1+|x|^2)^{\alpha/2}$, $0<\alpha\le2$, providing a positive result for polynomial growth at infinity. The examples illustrate that the structure of the coefficient matrix matters beyond the magnitude of its growth or singularity.

\medskip

Throughout, $L_p$ denotes the nonnegative operator for which the diffusion semigroup is $T_p(t)=e^{-tL_p}$. In particular, $-L_p$ is its infinitesimal generator.

\section{Non-analyticity in $L^1$ for Locally Unbounded Diffusion Coefficients}
\label{sec:local}

Both negative examples of this paper, the one in this section and the one in Section~\ref{sec:voigt}, use quasimodes, following Voigt~\cite{Voigt96}. We use the standard characterization of analytic semigroups
(see, e.g., \cite[Thm.~II.4.6]{EngelNagel}, applied to the shifted semigroup $e^{-\omega t}T_1(t)$): if $T_1$ is analytic, then there exist $\omega\ge0$, $\theta\in(0,\pi/2)$, and $C>0$ such that
\begin{equation}\label{eq:sector}
\|(L_1-\lambda)u\|_1\ge\frac{|\lambda+\omega|}{C}\,\|u\|_1,
\qquad u\in D(L_1),\quad \lambda+\omega\ne0,\quad
|\arg(\lambda+\omega)|\ge\theta.
\end{equation}
For bounded analytic semigroups one can take $\omega=0$. Consequently, analyticity fails if the following condition holds: for every $s>0$ there are $u_n\in D(L_1)\setminus\{0\}$ and
$\kappa_n\to\infty$ such that, for $\lambda_n=\kappa_n(s^2+is)$,
\begin{equation}\label{eq:nonanalyticity-criterion}
\frac{\|(L_1-\lambda_n)u_n\|_1}{|\lambda_n|\,\|u_n\|_1}
\longrightarrow0\qquad(n\to\infty).
\end{equation}
Indeed, if $T_1$ were analytic, take $\omega,\theta$ from \eqref{eq:sector} and fix $s>0$ with $\arctan(1/s)>\theta$. Since $\kappa_n\to\infty$, we have $\arg(\lambda_n+\omega)\to\arctan(1/s)$, so $|\arg(\lambda_n+\omega)|\ge\theta$ for large $n$. Moreover, $|\lambda_n+\omega|\ge|\lambda_n|$ because
$\operatorname{Re}\lambda_n>0$. Thus \eqref{eq:sector} bounds the ratio in \eqref{eq:nonanalyticity-criterion} below by $1/C$, a contradiction.

The quasimode constructions rely on the following computation for the operator $B=-\partial_x(x^2\partial_x)$. The functions $x^{-1+is}$ are formal eigenfunctions of $B$ with eigenvalue $s^2+is$.

\begin{lm}\label{lem:1d}
Let $s>0$, $N\ge1$, and $\tau_0\in\mathbb R$. Let $\psi\in C_c^\infty((-1,1))$ be nonzero, $P(\tau)=\psi((\tau-\tau_0)/N)$ and $v(x)=x^{-1+is}P(\log x)$, $x>0$. Then
$$-\partial_x(x^2\partial_xv)=(s^2+is)\,v+h,\qquad \|h\|_1\le \frac{C_{s,\psi}}{N}\,\|v\|_1.$$
\end{lm}
\begin{proof}
Put $\tau=\log x$ and $V(\tau)=v(e^\tau)=e^{(-1+is)\tau}P(\tau)$.
Since $\partial_x=x^{-1}\partial_\tau$, we have
$$Bv(e^\tau)=-(\partial_\tau^2+\partial_\tau)V(\tau).$$
Differentiating gives
$$Bv=(s^2+is)v+h,\qquad
h=x^{-1+is}\bigl((1-2is)P'(\log x)-P''(\log x)\bigr).$$
The substitution $\tau=\log x$ yields
$$\|v\|_1=N\|\psi\|_1,\qquad
\|x^{-1+is}P'(\log x)\|_1=\|\psi'\|_1,\qquad
\|x^{-1+is}P''(\log x)\|_1=N^{-1}\|\psi''\|_1.$$
Thus, since $N\ge1$,
$$\|h\|_1\le |1-2is|\,\|\psi'\|_1+N^{-1}\|\psi''\|_1
\le \frac{C_{s,\psi}}N\|v\|_1,$$
where $C_{s,\psi}=(|1-2is|\,\|\psi'\|_1+\|\psi''\|_1)/\|\psi\|_1$.
\end{proof}

\begin{thm}\label{thm:local}
Define
\begin{equation}\label{eq:local-explicit-a}
a(x,y)=\begin{cases}
1+\dfrac{x^2}{(x^2+y^2)^{3/2}},&(x,y)\ne(0,0),\\
1,&(x,y)=(0,0).
\end{cases}
\end{equation}
Then $a\geq1$, $a$ is finite everywhere, and
\begin{equation}\label{eq:local-props}
a\in L^1_{\mathrm{loc}}(\mathbb R^2),\qquad
 a\in C^\infty(\mathbb R^2\setminus\{0\}),\qquad
\operatorname*{ess\,sup}_{x^2+y^2<r^2}a(x,y)=+\infty
\quad(r>0).
\end{equation}
Let
$$\boxed{A=\operatorname{diag}(a,1)}$$
and let $L_2$ be the nonnegative self-adjoint operator associated with the closure of
\begin{equation}\label{eq:local-form}
\mathfrak a_0[u,v]=\int\limits_{\mathbb R^2}
\bigl(a u_x\overline{v_x}+u_y\overline{v_y}\bigr)\,\mathrm{d}x\,\mathrm{d}y,
\qquad u,v\in C_c^\infty(\mathbb R^2).
\end{equation}
Then the semigroup $T_1(t)$ on $L^1(\mathbb R^2)$, associated with
$e^{-tL_2}$, is not analytic.
\end{thm}

\begin{proof}
The properties in \eqref{eq:local-props}
follow from the explicit formula for $a(x,y)$. In particular, polar coordinates give
$$\int_{B_R}x^2(x^2+y^2)^{-3/2}\,\mathrm{d}x\,\mathrm{d}y =\int_0^R\int_0^{2\pi}\cos^2\theta\,\mathrm{d}\theta\,\mathrm{d}r =\pi R, $$
which proves the required local integrability.

Since $A\geq I$ and its entries belong to $L^1_{\mathrm{loc}}$,
the form \eqref{eq:local-form} is densely defined and closable: since $A\ge I$, convergence of gradients in the weighted energy norm implies convergence in $L^2$, and the distributional gradient is closable in $L^2$.
Its closure is a Dirichlet form by \cite[Theorem~3.1.1]{FOT}. The associated semigroup is symmetric and submarkovian. It extends consistently to a strongly continuous contraction semigroup on $L^1$.

Let $L=-\partial_x(a\partial_x)-\partial_y^2$ on $\mathbb R^2\setminus\{0\}$.
Let $\varphi\in C_c^\infty(\mathbb R^2\setminus\{0\})$.
Since the coefficients are smooth away from the origin,
$L\varphi\in C_c^\infty(\mathbb R^2\setminus\{0\})$.
Integration by parts gives $\varphi\in D(L_2)$ and $L_2\varphi=L\varphi$.
Since $\varphi,L\varphi\in L^1\cap L^2$, consistency of resolvents
implies that $\varphi\in D(L_1)$ and $L_1\varphi=L\varphi$.

Choose nonzero $\psi\in C_c^\infty((-1,1))$, fix $s>0$, and for
small $r>0$ put $\ell_r=|\log r|$, $N_r=\ell_r/16$, $\tau_0=-19N_r$\footnote{The choice of $\tau_0$ ensures that
 $\tau_0+N_r\to-\infty$ as $r\downarrow0$.
 This is needed to localize the support of $v$
 near the origin while letting $N_r\to\infty$.
 The constants $16$ and $19$ are chosen so that
 the support of $v$ lies in the interval $[r^{5/4},r^{9/8}]$.
 More generally, one could use an interval $[r^\alpha,r^\beta]$ with
 $1<\beta<\alpha<3/2$. These restrictions ensure that both $x/r$ and
 $c_r^{-1}x^{-2}$ tend uniformly to zero on the support of $v$ as $r\downarrow0$.}, $c_r=r^{-3}$,
\begin{equation}\label{eq:single-quasimode}
v(x)=x^{-1+is}\psi\!\Bigl(\frac{\log x-\tau_0}{N_r}\Bigr),\quad
g(y)=\psi\!\Bigl(\frac{y-r}{r^{5/4}}\Bigr),\quad
u_r(x,y)=v(x)\,g(y)
\end{equation}
for $x>0$, and $u_r=0$ for $x\le0$. Here $\|u_r\|_1=\|v\|_1\|g\|_1$. Let $\lambda_r=c_r(s^2+is)$.
Let $h$ be the remainder in Lemma~\ref{lem:1d}, and put $P(\tau)=\psi((\tau-\tau_0)/N_r)$.
Since $\operatorname{supp}\psi\subset(-1,1)$ and $\tau_0=-19N_r$, on the support of $u_r$ we have
$$-\frac54\ell_r=-20N_r\le\log x\le-18N_r =-\frac98\ell_r. $$
Hence, on the support of $u_r$,
$$ r^{5/4}\le x\le r^{9/8},\qquad |y-r|\le r^{5/4}.$$
Consequently $u_r\in C_c^\infty(\mathbb R^2\setminus\{0\})$ for sufficiently small $r$. Its support lies in a neighborhood of the origin, and $x/r\le r^{1/8}\to0$, $y/r=1+O(r^{1/4})$. To apply Lemma~\ref{lem:1d}, we approximate the diffusion coefficient $a$ by $c_rx^2$ on the support of $u_r$. The difference between these coefficients gives rise to an additional term in the residual $(L-\lambda_r)u_r$. To estimate this term, put $b_r=a-c_rx^2$. On $\operatorname{supp}u_r$ we have $x/r\le r^{1/8}$ and $y/r=1+O(r^{1/4})$. Consequently,
$$ \frac{x^2+y^2}{r^2}=1+O(r^{1/4}). $$
Put
$$q_r(x,y)=r^3(x^2+y^2)^{-3/2}.$$
Then $q_r=1+O(r^{1/4})$ and $x^2/(x^2+y^2)=O(r^{1/4})$, uniformly on $\operatorname{supp}u_r$.
We have the following identities:
$$\frac{b_r}{c_rx^2}=\frac{r^3}{x^2}+q_r-1,\qquad
\frac{\partial_xb_r}{c_rx}=2(q_r-1)-3q_r\frac{x^2}{x^2+y^2}.$$
Since $r^3/x^2\le r^{1/2}$, these identities imply
\begin{equation}\label{eq:single-coefficient-est}
 \frac{|b_r|}{c_rx^2}+\frac{|\partial_xb_r|}{c_rx}\le C\,r^{1/4}
 \qquad\text{on }\operatorname{supp}u_r .
\end{equation}

We now estimate the residual $(L-\lambda_r)u_r$. In the following estimates, the implicit constants may depend on $s$ and $\psi$, but not on $r$. By Lemma~\ref{lem:1d},
$$ (L-\lambda_r)u_r=c_r\,h\,g-\partial_x(b_r\partial_xu_r)-\partial_y^2u_r.$$
Hence
$$\|c_rhg\|_1\le C_{s,\psi}N_r^{-1}c_r\|u_r\|_1.$$
For the coefficient error, direct differentiation gives
$$\partial_xv=x^{-2+is}\bigl((-1+is)P+P'\bigr)$$
and
$$\partial_x^2v=x^{-3+is}\bigl((-2+is)(-1+is)P +(-3+2is)P'+P''\bigr),$$
with $P,P',P''$ evaluated at $\tau=\log x$. Consequently,
$$\|x\partial_xv\|_1+\|x^2\partial_x^2v\|_1 \le C_s\bigl(\|P\|_1+\|P'\|_1+\|P''\|_1\bigr) =O(\|v\|_1).$$
Here we used $\|P\|_1=N_r\|\psi\|_1$, $\|P'\|_1=\|\psi'\|_1$, $\|P''\|_1=N_r^{-1}\|\psi''\|_1$, and $N_r\ge1$.
By \eqref{eq:single-coefficient-est},
$$\begin{aligned}
\|\partial_x(b_r\partial_xu_r)\|_1
&\le Cr^{1/4}c_r
\bigl(\|x\partial_xv\|_1+\|x^2\partial_x^2v\|_1\bigr)\|g\|_1\\
&=O(r^{1/4}c_r\|u_r\|_1).
\end{aligned}$$
Finally, $g(y)=\psi((y-r)/r^{5/4})$ implies
$$\frac{\|g''\|_1}{\|g\|_1} =r^{-5/2}\frac{\|\psi''\|_1}{\|\psi\|_1},$$
so
$$\|\partial_y^2u_r\|_1 \le C_\psi r^{1/2}c_r\|u_r\|_1.$$
Combining these three bounds gives
$$\frac{\|(L_1-\lambda_r)u_r\|_1}{c_r\|u_r\|_1} =O\bigl(N_r^{-1}+r^{1/4}+r^{1/2}\bigr).$$
Since $|\lambda_r|=c_r|s^2+is|$, we conclude
\begin{equation}\label{eq:single-residual}
\frac{\|(L_1-\lambda_r)u_r\|_1}{|\lambda_r|\,\|u_r\|_1}
=O\bigl(\ell_r^{-1}+r^{1/4}\bigr)\longrightarrow0
\qquad(r\downarrow0).
\end{equation}
(Here $u_r\in D(L_1)$ and $L_1u_r=Lu_r$, as shown at the beginning of the proof.)
Thus \eqref{eq:nonanalyticity-criterion} holds with $\kappa_n=c_{r_n}=r_n^{-3}\to\infty$,
$r_n\downarrow0$, for every $s>0$. Hence $T_1$ is not analytic.
\end{proof}

\begin{remark}
The conclusion of Theorem~\ref{thm:local} also holds on any bounded open set $\Omega\subset\mathbb R^2$ containing the origin, with Dirichlet boundary conditions.
\end{remark}

\section{Analyticity in $L^1$ for Locally Unbounded Diffusion Coefficients}\label{sec:radial}
We now consider the scalar diffusion matrix
$$ \boxed{A(x)=(1+|x|^{-1})I},\qquad x\in\mathbb R^2\setminus\{0\},$$
on the whole plane. Let $\mathcal E$ be the closure in $L^2(\mathbb R^2)$ of
$$ \mathcal E_0(u,v)=\int\limits_{\mathbb R^2}(1+|x|^{-1})
 \nabla u\cdot\overline{\nabla v}\,\mathrm{d}x, \qquad u,v\in C_c^\infty(\mathbb R^2).$$
This form is densely defined and closable, and its closure is a
Dirichlet form (see \cite[Section~3.1]{FOT}).

\begin{thm}\label{thm:radial}
The semigroup associated with $\mathcal E$ extends to a bounded analytic semigroup on $L^1(\mathbb R^2)$ with angle $\pi/2$.
\end{thm}
\medskip\noindent
\emph{Idea of the proof.} We use a radial change of variables to transform the diffusion matrix into a uniformly elliptic one. This introduces a weighted measure in place of Lebesgue measure. The new measure satisfies the volume doubling property and a Poincar\'e inequality. These properties yield Gaussian heat-kernel estimates, which in turn imply bounded analyticity of the semigroup on $L^1$.
\begin{proof}
Put $m(r)=1+r^{-1}$ and define
$$ F(r)=\int\limits_0^r m(t)^{-1/2}\,\mathrm{d}t =\int\limits_0^r\sqrt{\frac{t}{1+t}}\,\mathrm{d}t, \qquad
 \Psi(x)=\frac{F(|x|)}{|x|}x.$$
Since $F'(r)>0$, $F(0)=0$, and $F(r)\to\infty$ as $r\to\infty$, $\Psi$ is a homeomorphism of $\mathbb R^2$ and a smooth diffeomorphism away from the origin. Set $Uu=u\circ\Psi^{-1}$. In polar coordinates, the transformation $y=\Psi(x)$ takes $(r,\theta)$ to $(F(r),\theta)$. Hence the Lebesgue measure in the $x$-plane is given by
$$ \mathrm dx=\frac{r}{F(r)F'(r)}\,\mathrm dy. $$
The change of variables defines the measure $\mu$ on $\mathbb R^2$ by
$$ \mathrm{d}\mu(y)=w(y)\,\mathrm{d}y,\qquad
w(y)=\frac{r}{F(r)F'(r)},\quad r=F^{-1}(|y|),\quad y\ne0.$$
Hence $U$ is a unitary map $L^2(\mathbb R^2,\mathrm dx)\to L^2(\mathbb R^2,\mu)$.
Define the transformed form on $C_c^\infty(\mathbb R^2)$ by
$$ \widetilde{\mathcal E}_0(f,g)=\int\limits_{\mathbb R^2}(G(y)\nabla f)\cdot\overline{\nabla g}\,\mathrm{d}\mu(y).$$
For $u\in C_c^\infty(\mathbb R^2)$, the change of variables gives
$$ \mathcal E_0(u,u)=\widetilde{\mathcal E}_0(Uu,Uu).$$
To describe $G$, set $r=F^{-1}(|y|)$ and $e_y=y/|y|$ for $y\ne0$. Then
$$ G(y)=e_y\otimes e_y+m(r)\left(\frac{F(r)}r\right)^2(I-e_y\otimes e_y).$$
Here $e_y\otimes e_y$ and $I-e_y\otimes e_y$ are the orthogonal projections onto the radial and tangential directions, respectively. The eigenvalues of $G(y)$ are $m(r)(F(r)/r)^2$ and $1$. Since $F'(t)=\sqrt{t/(1+t)}$ is increasing, $F(r)\le rF'(r)$. Also, for $0\le t\le r$ we have $F'(t)\ge\sqrt{t/(1+r)}$, and hence
$$ \frac{2r^{3/2}}{3\sqrt{1+r}}\le F(r)\le rF'(r). $$
As $m(r)=(1+r)/r$ and $m(r)F'(r)^2=1$, it follows that
$$ \frac49\le m(r)\left(\frac{F(r)}r\right)^2\le1. $$
Consequently,
$$ \frac49 I\le G(y)\le I\qquad\text{for a.e. }y. $$
Moreover,
$$ F(r)\sim\frac23r^{3/2}\quad(r\downarrow0), \qquad F(r)\sim r\quad(r\to\infty).$$
Since $F'(r)=\sqrt{r/(1+r)}$, these asymptotics and the change-of-variables formula above give
$$ w(y)\asymp 1+|y|^{-2/3}.$$
Both $1$ and $|y|^{-2/3}$ are $A_2$ Muckenhoupt weights (see \cite[Example~7.1.7]{Grafakos}). Since the class $A_2$ is closed under addition and under equivalence of weights, we have $w\in A_2(\mathbb R^2)$. In particular, the $A_2$ condition implies the volume doubling property for $\mu$. The weighted Poincar\'e inequality holds with constants independent of the center and radius of the ball (see \cite[Theorem~1.5]{FKS}).

\medskip
\noindent\emph{Form domains.} Let $\mathcal D_0$ consist of functions in $C_c^\infty(\mathbb R^2)$ that are constant near the origin. Since $\Psi$ is a diffeomorphism away from the origin, $U\mathcal D_0\subset C_c^\infty(\mathbb R^2)$. We show that $\mathcal D_0$ and $U\mathcal D_0$ are cores for the closures of the original form and the transformed form initially defined on $C_c^\infty(\mathbb R^2)$, respectively.

Let $f$ be compactly supported, continuous on $\mathbb R^2$, and smooth away from the origin. Suppose that, for some $\kappa\in\{1,\frac32\}$,
$$ |f(x)-f(0)|\le C|x|^\kappa,\qquad |\nabla f(x)|\le C|x|^{\kappa-1} $$
near the origin. Choose a smooth radial cutoff $\chi_\varepsilon$ that vanishes on $B(0,\varepsilon)$, equals $1$ outside $B(0,2\varepsilon)$, and satisfies $|\nabla\chi_\varepsilon|\le C/\varepsilon$. Set
$$ f_\varepsilon=f(0)+\chi_\varepsilon(f-f(0)). $$
Then $f_\varepsilon\in\mathcal D_0$. Using $m(r)=1+r^{-1}$ and polar coordinates, we obtain
$$ \mathcal E_0(f-f_\varepsilon)\le C\varepsilon^{2\kappa-1}\longrightarrow0. $$
Also, $f_\varepsilon\to f$ in $L^2(\mathbb R^2,\mathrm dx)$.

For $u\in C_c^\infty(\mathbb R^2)$, apply this estimate to $f=u$ with $\kappa=1$. For $v\in C_c^\infty(\mathbb R^2)$, apply it to $f=v\circ\Psi$ with $\kappa=\frac32$. Indeed, near the origin,
$$ |\Psi(x)|=O(|x|^{3/2}),\qquad |D\Psi(x)|=O(|x|^{1/2}). $$
In the second case, $Uf_\varepsilon\in U\mathcal D_0$ converges to $v$ in the transformed form norm. Thus both core claims follow, and $U$ identifies the closures of the two forms.

\medskip

Let $H$ be the nonnegative self-adjoint operator on $L^2(\mathbb R^2,\mu)$ associated with the transformed closed form. Its energy measure is
$$ \mathrm d\Gamma(v,v)=(G\nabla v)\cdot\nabla v\,\mathrm d\mu. $$
The form is regular and strongly local: its closure has $C_c^\infty(\mathbb R^2)$ as a core, and its energy depends only on gradients. In the notation of \cite[formula~(1.1)]{SturmIII}, define the intrinsic distance by
$$ d_G(y,y')=\sup\bigl\{f(y)-f(y'): f\in\mathcal F_{\mathrm{loc}}\cap C(\mathbb R^2),\ \mathrm d\Gamma(f,f)\le\mathrm d\mu\bigr\}. $$
Here $\mathcal F_{\mathrm{loc}}$ is the local form domain. Since $w\ge c>0$ and $G\ge\frac49 I$, its elements belong to $H^1_{\mathrm{loc}}(\mathbb R^2)$. The function $f(\xi)=|\xi-y'|$ belongs to the local form domain and satisfies $\mathrm d\Gamma(f,f)\le\mathrm d\mu$, since $G\le I$. Hence $d_G(y,y')\ge|y-y'|$. Conversely, any admissible $f$ satisfies $|\nabla f|\le3/2$ almost everywhere, and therefore is $3/2$-Lipschitz. Thus
$$ |y-y'|\le d_G(y,y')\le\frac32|y-y'|. $$
In particular, the form is strongly regular in the sense of \cite[Section~1.D]{SturmIII}. The intrinsic metric induces the Euclidean topology and is complete, with compact closed balls. Let $B_{d_G}(y,r)$ and $B_E(y,r)$ denote the intrinsic
and Euclidean open balls of radius $r$ centered at $y$, respectively. Then
$$ B_E(y,2r/3)\subset B_{d_G}(y,r)\subset B_E(y,r)\subset B_{d_G}(y,2r). $$
The $A_2$ doubling property therefore transfers to intrinsic balls. To verify the weak Poincar\'e inequality, write $B=B_{d_G}(y,r)$ and $D=B_E(y,r)$. The weighted Euclidean Poincar\'e inequality and $|\nabla v|^2\le\frac94(G\nabla v)\cdot\nabla v$ yield
$$\int\limits_B |v-v_B|^2\,\mathrm d\mu
\le\int\limits_D |v-v_D|^2\,\mathrm d\mu
\le Cr^2\int\limits_D |\nabla v|^2\,\mathrm d\mu
\le\frac94Cr^2\int\limits_{B_{d_G}(y,2r)}\mathrm d\Gamma(v,v).$$
This is precisely Property~(Ic) of Sturm, with enlargement factor $2$.
Thus $(\mathbb R^2,d_G,\mu)$ satisfies Sturm's properties (Ia), (Ib), and (Ic) globally. By \cite[Theorem~3.5]{SturmIII}, the parabolic Harnack inequality holds. The heat-kernel regularity results in \cite[Proposition~3.1 and Section~4.A]{SturmIII} give a jointly continuous real-time kernel $p_t(y,y')$ with respect to $\mu$, so that
$$ (e^{-tH}f)(y)=\int_{\mathbb R^2}p_t(y,y')f(y')\,\mathrm d\mu(y'). $$
By \cite[Corollary~4.2 and the remark following Theorem~4.1]{SturmIII}, the kernel satisfies the real-time Gaussian estimate\footnote{Gaussian heat-kernel estimates for uniformly elliptic operators are classical. We refer to Sturm's results because they apply directly to the present weighted setting. For complex-time estimates, we use the general approach of Coulhon--Sikora, which extends earlier methods of Davies to metric measure spaces.}
$$  0\le p_t(y,y')\le \frac{C}{\sqrt{\mu(B(y,\sqrt t))\,\mu(B(y',\sqrt t))}}
 \exp\!\left(-c\frac{|y-y'|^2}{t}\right),\qquad t>0.$$

Euclidean and intrinsic balls are comparable by the inclusions above and volume doubling.

\medskip
\noindent\emph{Davies--Gaffney estimate.}
Let $\mathcal O_1,\mathcal O_2\subset\mathbb R^2$ be open, and put $r=\operatorname{dist}_E(\mathcal O_1,\mathcal O_2)$. Davies' exponential-weight
argument (see the proof of \cite[Theorem~3.3]{CoulhonSikora}) applies with $\xi=\kappa\operatorname{dist}_E(\cdot,\mathcal O_1)$. Indeed, $\xi$ is Lipschitz and
$(G\nabla\xi)\cdot\nabla\xi\le|\nabla\xi|^2\le\kappa^2$. For $f_i\in L^2(\mathcal O_i,\mu)$, the weighted energy estimate and optimization in $\kappa$ give
$$ |\langle e^{-tH}f_1,f_2\rangle_{L^2(\mu)}| \le e^{-r^2/(4t)}\|f_1\|_2\|f_2\|_2,\qquad t>0. $$

Put $V(y,r)=C_0\mu(B_E(y,r))$, where $C_0>0$ is chosen sufficiently small. This function is nondecreasing in $r$ and continuous in $y$, since Euclidean spheres have $\mu$-measure zero. It satisfies the doubling condition \cite[(4.11)]{CoulhonSikora}. Moreover, the real-time Gaussian estimate on the diagonal and $B_E(y,\tfrac23\sqrt t)\subset B_{d_G}(y,\sqrt t)$ show that
$$ p_t(y,y)V(y,\sqrt t)\le1 $$
for a suitable choice of $C_0$, uniformly in $y$ and $t>0$.

By symmetry and the semigroup property,
$$ \|p_b(y,\cdot)-p_b(y',\cdot)\|_{L^2(\mu)}^2 =p_{2b}(y,y)+p_{2b}(y',y')-2p_{2b}(y,y'). $$
Thus the continuity of the real-time kernel implies that $y\mapsto p_b(y,\cdot)$ is continuous in $L^2(\mu)$ for every $b>0$. For $0<b<\tfrac12\operatorname{Re}z$, the factorization
$$ e^{-zH}=e^{-bH}e^{-(z-2b)H}e^{-bH} $$
gives the representation
$$
p_z(y,y')=\int\limits_{\mathbb R^2} p_b(y,\xi)\bigl(e^{-(z-2b)H}p_b(y',\cdot)\bigr)(\xi)\,\mathrm d\mu(\xi).
$$
Since $e^{-(z-2b)H}$ is bounded on $L^2(\mu)$ and
$y\mapsto p_b(y,\cdot)$ is continuous in $L^2(\mu)$, the complex-time kernel
is jointly continuous in the spatial variables. Thus the hypotheses of the complex-time kernel estimates in
\cite[Theorem~4.4]{CoulhonSikora} are satisfied for the Euclidean metric
and the volume function $V$. By
\cite[Theorem~4.4, estimates~(4.13)--(4.14)]{CoulhonSikora},
the complex-time kernel satisfies an off-diagonal Gaussian estimate
with a polynomial factor and an on-diagonal bound. For $0<\eta<1$
and $|z-t|\le\eta t$, we have $|z|\asymp_\eta t$ and
$\operatorname{Re}(1/z)\asymp_\eta t^{-1}$. The doubling property
and absorption of the polynomial factor into the exponential yield
$$ |p_z(y,y')|\le \frac{C_\eta}{\sqrt{\mu(B_E(y,\sqrt t))\,\mu(B_E(y',\sqrt t))}}
 \exp\!\left(-c_\eta\frac{|y-y'|^2}{t}\right), \qquad |z-t|\le\eta t.$$
By volume doubling, the complex-time Gaussian estimate gives
$$\sup_{\substack{t>0\\|z-t|\le\eta t}}\sup_{y\in\mathbb R^2}\int_{\mathbb R^2}|p_z(y,y')|\,\mathrm d\mu(y')<\infty,$$
and the same bound holds with $y$ and $y'$ exchanged. Consequently,
$$\sup_{\substack{t>0\\|z-t|\le\eta t}}\|e^{-zH}\|_{L^1(\mu)\to L^1(\mu)}<\infty.$$
These bounds extend $e^{-zH}$ from $L^1(\mu)\cap L^2(\mu)$ by density to bounded operators on $L^1(\mu)$, uniformly on every proper subsector. For $f\in L^1(\mu)\cap L^2(\mu)$ and $g\in L^\infty(\mu)\cap L^2(\mu)$, the function $z\mapsto\langle e^{-zH}f,g\rangle$ is holomorphic by $L^2$ holomorphy. Since the $L^1(\mu)$-norm can be computed by duality against functions in $L^\infty(\mu)\cap L^2(\mu)$, local uniform $L^1$ boundedness implies strong $L^1$ holomorphy. Density extends this to all $f\in L^1(\mu)$, and the semigroup law follows by consistency with $L^2$. Strong continuity at zero follows from the submarkovian real-time semigroup and density. Finally, $U$ is an isometry between $L^1(\mathbb R^2,\mathrm{d}x)$ and $L^1(\mathbb R^2,\mu)$, which proves the assertion.
\end{proof}

\begin{remark}
The two locally unbounded examples have the same maximal order of singularity at the origin. Indeed, in the analytic example the diffusion matrix is $A_{\mathrm{iso}}(x)=(1+|x|^{-1})I$, whereas in the non-analytic example of Section~\ref{sec:local} it is $A_{\mathrm{aniso}}(x,y)=\operatorname{diag}(1+x^2(x^2+y^2)^{-3/2},1)$.
Writing $r=(x^2+y^2)^{1/2}$, their largest eigenvalues are $1+r^{-1}$ and $1+r^{-1}\cos^2\theta$, respectively.
In particular, $I\le A_{\mathrm{aniso}}\le A_{\mathrm{iso}}$ pointwise and both maximal eigenvalues have blow-up order $r^{-1}$ along the horizontal axis. The semigroup associated with $A_{\mathrm{iso}}$ is analytic on $L^1(\mathbb R^2)$, whereas the semigroup associated with $A_{\mathrm{aniso}}$ is not, as shown in Section~\ref{sec:local}. The examples therefore show that the maximal order of singularity alone does not determine $L^1$-analyticity. Their structures differ: one is isotropic, while the other is anisotropic.
\end{remark}

\section{Non-analyticity in $L^1$ for Growing Diffusion Coefficients}
\label{sec:voigt}

Voigt~\cite{Voigt96} considered an example of a diffusion operator with a degenerate coefficient matrix and showed, in particular, that the associated semigroup is not analytic in $L^1$. This might suggest that the failure of analyticity is caused by the degeneracy of the diffusion matrix. The following modification of Voigt's example shows that this is not the case.

In Voigt's example, the diffusion matrix is
$$A_V(x,y)=\begin{pmatrix}yx^2&0\\0&0\end{pmatrix}$$
on the positive quadrant. On $M=(1,\infty)^2$, consider instead
$$ \boxed{A(x,y)=\begin{pmatrix}yx^2&0\\0&1\end{pmatrix}},\qquad
 L=-\partial_x(yx^2\partial_x)-\partial_y^2. $$
Here $A\ge I$ is smooth and uniformly positive definite. Let $L_1$ denote the nonnegative generator of the $L^1$-semigroup associated with the closure of the Dirichlet form $\int\limits_M(yx^2|u_x|^2+|u_y|^2)\,\mathrm{d}x\,\mathrm{d}y$ initially defined on $C_c^\infty(M)$. Since $A\ge I$ and its entries are locally bounded, this form is densely defined and closable by the same standard argument used in Section~\ref{sec:local}. Its closure is a Dirichlet form. Nevertheless, this semigroup is not analytic.

We give the quasimode argument, using Lemma~\ref{lem:1d}. Fix $s>0$ and choose a nonzero function
$\psi\in C_c^\infty((-1,1))$. For large $Y$, set
$$N=\sqrt Y,\qquad \zeta=s^2+is,\qquad \lambda=Y\zeta,$$
and define
\begin{align*}
P(\tau)&=\psi\left(\frac{\tau-2N}{N}\right),
&v(x)&=x^{-1+is}P(\log x),\\
g(y)&=\psi\left(\frac{y-Y}{N}\right),
&u(x,y)&=v(x)g(y).
\end{align*}
We suppress the dependence on $Y$ in the notation. For sufficiently large $Y$, $u\in C_c^\infty(M)\subset D(L_1)$ and $L_1u=Lu$, as in the proof of Theorem~\ref{thm:local}.
Writing $B=-\partial_x(x^2\partial_x)$, we have $L=yB-\partial_y^2$. Since $u(x,y)=v(x)g(y)$, we have
$$Lu =-\partial_x(yx^2v'g)-\partial_y^2(vg) =ygBv-vg''.$$
Using $\lambda=Y\zeta$, we obtain
\begin{equation}\label{eq:voigt-residual}
(L-\lambda)u =ygBv-Y\zeta vg-vg'' =yg(B-\zeta)v+\zeta(y-Y)vg-vg''.
\end{equation}
By Lemma~\ref{lem:1d},
\begin{equation}\label{eq:voigt-lemma-bound}
\|(B-\zeta)v\|_1\le\frac{C_{s,\psi}}{N}\|v\|_1.
\end{equation}
On $\operatorname{supp}g$ we have $|y-Y|\le N$ and $y\le Y+N$. Moreover, the substitution $t=(y-Y)/N$ gives
$$\frac{\|g''\|_1}{\|g\|_1}
=N^{-2}\frac{\|\psi''\|_1}{\|\psi\|_1}.$$
Together with \eqref{eq:voigt-residual} and \eqref{eq:voigt-lemma-bound}, these estimates yield
$$\begin{aligned}
\frac{\|(L-\lambda)u\|_1}{|\lambda|\,\|u\|_1}
&\le \frac{C_{s,\psi}(Y+N)}{|\zeta|YN}
+\frac NY+\frac{\|\psi''\|_1}{|\zeta|\,\|\psi\|_1YN^2}\\
&=O(Y^{-1/2})\longrightarrow0
\qquad(Y\to\infty),
\end{aligned}$$
where $N=\sqrt Y$ and $\|u\|_1=\|v\|_1\|g\|_1$.

For each fixed $s>0$, these quasimodes satisfy \eqref{eq:nonanalyticity-criterion} with $\kappa=Y\to\infty$.
Thus they contradict the shifted sectorial resolvent estimate required for $L^1$-analyticity, as in Section~\ref{sec:local}. The failure of analyticity persists after the degeneracy of Voigt's diffusion matrix has been removed.

\section{Analyticity in $L^1$ for Growing Diffusion Coefficients}
\label{sec:ForLo}

As a positive counterpart to the preceding example of growth at infinity, consider
$$\boxed{A(x)=a(x)I=(1+|x|^2)^{\alpha/2}I},\qquad 0<\alpha\leq2.$$
The corresponding differential operator is
$$L=-\operatorname{div}(a\nabla).$$
Writing $-L=a\Delta+b\cdot\nabla$ with $b=\nabla a$ brings $-L$ into the class studied by Fornaro and Lorenzi~\cite{ForLo}. Direct differentiation gives
$$ \nabla a=\alpha x(1+|x|^2)^{\alpha/2-1},\qquad \Delta a=\alpha d(1+|x|^2)^{\alpha/2-1} +\alpha(\alpha-2)|x|^2(1+|x|^2)^{\alpha/2-2}.$$
In particular $a\geq1$, $|\nabla a|\leq\alpha\sqrt a$ and $\Delta a\in L^\infty(\mathbb R^d)$.
The hypotheses of Fornaro and Lorenzi~\cite[Section~4, Hypotheses~4.1]{ForLo} are satisfied: $a\in C^2$, $a\ge1$, $\Delta a\in L^\infty$, and $|\nabla a|,|b|\le C\sqrt a$ with $b=\nabla a$. Their Theorem~4.3 yields a strongly continuous analytic semigroup on $L^1(\mathbb R^d)$ generated by the realization
$$\mathcal A_1u=a\Delta u+b\cdot\nabla u,\qquad D(\mathcal A_1)=\{u\in L^1:\sqrt a\,\nabla u,\ a\Delta u\in L^1\},$$
where derivatives are understood distributionally. By their Lemma~4.2, $C_c^\infty(\mathbb R^d)$ is dense in this domain for the norm $\|u\|_1+\|\sqrt a\,\nabla u\|_1+\|a\Delta u\|_1$. The estimate (4.2) of that lemma, together with $|b|\le C\sqrt a$, shows that this norm is equivalent to the graph norm of $\mathcal A_1$. Consequently, $C_c^\infty$ is an operator core and $-\mathcal A_1=\overline{L_{\min}}$, where $L_{\min}=-\operatorname{div}(a\nabla)$ on $C_c^\infty$.

For completeness, let $L_2$ be the nonnegative self-adjoint operator associated with the closure of the symmetric Dirichlet form $\int\limits_{\mathbb R^d}a|\nabla u|^2\,\mathrm{d}x$ on $C_c^\infty$,
and let $L_1$ be the generator (with nonnegative sign) of its consistent $L^1$ contraction semigroup. Consistency of the resolvents implies $L_1\supset L_{\min}$. Since $L_1$ is closed, $L_1\supset\overline{L_{\min}}=-\mathcal A_1$. Both $-L_1$ and $\mathcal A_1$ generate $C_0$-semigroups; taking a sufficiently large positive $\lambda$ in the resolvent sets of both operators shows that this inclusion is an equality. Thus $L_1=-\mathcal A_1$, and the semigroup associated with the symmetric form is analytic on $L^1(\mathbb R^d)$.

\begin{remark}
Theorem~4.3 of Fornaro and Lorenzi~\cite{ForLo} establishes analyticity, but does not assert bounded analyticity. Nevertheless, for every $0<\alpha\leq2$, there exist $\omega>0$ and $\theta>0$ such that
$$\sup_{z\in\Sigma_\theta}\|e^{-z(L_1+\omega I)}\|_{1\to1}<\infty,$$
where $\Sigma_\theta=\{z\in\mathbb C\setminus\{0\}:|\arg z|<\theta\}$. In fact, bounded analyticity without a shift fails when $\alpha=2$.

\end{remark}

\par\bigskip
As in the examples with local singularities, analyticity holds here for a radial coefficient and fails for the anisotropic example. However, the author has not been able to construct examples in which these contrasting phenomena occur for coefficients with the same growth rate at infinity.

\section{Concluding remarks}
The examples above show that both growth at infinity and a single interior singularity of the diffusion coefficients can destroy endpoint analyticity, whereas structured radial coefficients may preserve it.

The examples in Sections~2--4 are two-dimensional and can be extended to any dimension $d\ge3$. Indeed, replacing the diffusion matrix $A$ by
$$\widetilde A(x,z)=
\begin{pmatrix}
A(x)&0\\
0&I_{d-2}
\end{pmatrix},
\qquad (x,z)\in\Omega\times\R^{d-2},$$
we obtain the semigroup $\widetilde T_1(t)=T_1(t)\otimes S(t)$, where $S(t)$ is the heat semigroup on $L^1(\R^{d-2})$. Since $S(t)$ is analytic and preserves the integral, $\widetilde T_1$ is analytic if and only if $T_1$ is analytic. However, under this extension an isolated singularity becomes a singularity along $\{0\}\times\R^{d-2}$, and the radial examples no longer have radial diffusion matrices in $\R^d$.

We have not addressed the influence of domain geometry and boundary conditions on the loss of holomorphy.
Arendt and Batty \cite{AB1}, \cite{AB2} proved the analyticity of the semigroup generated by the Laplacian with Dirichlet boundary conditions in $L^1(\Omega)$ for arbitrary open sets $\Omega$.
Kunstmann~\cite{Kunstmann2001} constructed a uniformly elliptic second-order operator with $C^\infty$ coefficients, subject to Neumann boundary conditions on a planar domain, whose $L^1$-semigroup is not analytic. Kunstmann~\cite{Kunstmann2002} subsequently showed that there is a domain in $\R^2$ for which even the Neumann Laplacian itself fails to generate an analytic $L^1$-semigroup, so that domain geometry alone, without any degeneration or growth of the coefficients, can already be responsible for the loss of $L^1$-analyticity.

\section*{Acknowledgments}
AI tools were used during the preparation of this manuscript to assist with proofreading and checking mathematical calculations. The examples in Sections \ref{sec:local} and \ref{sec:voigt} were developed with the assistance of AI tools through a series of exchanges with the author, based on the author's initial ideas of using an anisotropic diffusion matrix and Voigt's approach. The final manuscript was thoroughly reviewed, revised, and verified by the author, who assumes sole responsibility for its content and mathematical accuracy.

\section*{Conflict of interest}
The author declares no conflict of interest.

\section*{Data availability statement}
Data sharing not applicable to this article as no datasets were generated or analysed during the current study.

\end{document}